\documentclass[11pt]{amsart}
\usepackage[T1]{fontenc}
\usepackage{amssymb}
\usepackage[dvipsnames,svgnames]{xcolor}
\usepackage{tikz}
\newif\ifbasic
\basicfalse

\ifbasic
  \IfFileExists{lmodern.sty}{\usepackage{lmodern}}{}
  \newcommand{\Needspace}[1]{}
  \newcommand{\texorpdfstring}[2]{#1}
\else
  \IfFileExists{txfonts.sty}{\usepackage[varg]{txfonts}}{%
    \IfFileExists{lmodern.sty}{\usepackage{lmodern}}{}}
  \IfFileExists{needspace.sty}{\usepackage{needspace}}{\newcommand{\Needspace}[1]{}}
  \usepackage[linktocpage=true,colorlinks=true,linkcolor=Blue,
    citecolor=BrickRed,urlcolor=RoyalBlue]{hyperref}
\fi

\numberwithin{equation}{section}
\newtheorem{lemma}{Lemma}[section]
\newtheorem{corollary}{Corollary}[section]
\newtheorem{proposition}{Proposition}[section]

\newtheorem{remark}{Remark}[section]

\newtheorem{mainresult}{Theorem}

\newcommand{\R}{\mathbb R}
\newcommand{\E}{\mathcal E}
\newcommand{\Pfun}{\mathcal P}
\newcommand{\Bmat}{\mathcal B}
\DeclareMathOperator{\diver}{div}
\DeclareMathOperator{\tr}{tr}
\DeclareMathOperator{\dist}{dist}
\DeclareMathOperator{\supp}{supp}
\DeclareMathOperator*{\esssup}{ess\,sup}
\DeclareMathOperator*{\essinf}{ess\,inf}
\newcommand{\Id}{\mathrm I}
\newcommand{\II}{\mathrm{II}}
\newcommand{\loc}{\mathrm{loc}}
\ifdefined\fint
  \newcommand{\avint}{\fint}
\else
  \newcommand{\avint}{\mathop{\mathchoice
    {\hbox{$\displaystyle\int\kern-1.07em-$}\kern.25em}
    {\hbox{$\textstyle\int\kern-.78em-$}\kern.12em}
    {\hbox{$\scriptstyle\int\kern-.56em-$}\kern.08em}
    {\hbox{$\scriptscriptstyle\int\kern-.40em-$}\kern.06em}}\nolimits}
\fi
\newcommand{\eqid}[1]{\leqno\hbox{\refstepcounter{equation}\label{#1}\normalfont(\theequation)}}

\title[Free transmission with arbitrary phase exponents]
{Regularity for free transmission problems \\with arbitrary phase exponents}
\author[D. J. Ara\'ujo]{Dami\~ao J. Ara\'ujo}
\address{Departamento de Matem\'atica, Universidade Federal da Para\'iba, Campus I, 58051-900, Jo\~ao Pessoa, PB, Brazil}
\email{araujo@mat.ufpb.br}
\author[E. V. Teixeira]{Eduardo V. Teixeira}
\address{Department of Mathematics, Oklahoma State University, 401 Mathematical
Sciences, Stillwater, OK 74078, USA}
\email{eduardo.teixeira@okstate.edu}
\ifbasic\else
\hypersetup{pdftitle={Regularity for free transmission problems with arbitrary phase exponents},
pdfauthor={Damiao J. Araujo and Eduardo V. Teixeira},bookmarksnumbered=true}
\fi

\begin{document}
\date{}

\begin{abstract}
We prove that local minimizers of $\int (|Du^+|^p+|Du^-|^q)\,dx$
are locally Lipschitz for arbitrary $1<p,q<\infty$. The main novelty
lies in the observation that the very quantity governing the
transmission law satisfies a uniformly elliptic differential
inequality across the entire zero set. Upon shrinking a ball
centered at a free boundary point by a fixed factor, either the
essential supremum of this quantity drops by a definite proportion
or the free boundary is a $C^{1,\alpha}$ graph in the smaller ball.
Where decay persists at every scale, the gradient vanishes at a
universal power rate. This alternative yields a first-order expansion
at every free boundary point, with estimates that remain uniform
as the slopes vanish. In particular, we prove that the gradient of each phase
is H\"older continuous up to the interface.
\end{abstract}

\maketitle


\section{Introduction}

In this paper we investigate the regularity of local minimizers of
the free transmission energy
$$
 \E_{p,q}(u;D):=\int_D\bigl(|Du^+|^p+|Du^-|^q\bigr)\,dx,
 \qquad u^\pm:=\max\{\pm u,0\}.
\eqid{eq:energy}
$$
Here $D$ is a subdomain of $\Omega\subset\R^n$, $n\ge2$, and the
exponents $1<p,q<\infty$ are arbitrary. We are particularly
interested in how the two laws of diffusion interact along the
a priori unknown interface separating the phases.

Let us first examine the simplest possible configuration. Given a
unit vector $\nu$ and two positive numbers $a,b$, the function
$$
 \Pi_{a,b,\nu}(x):=a(x\cdot\nu)^+-b(x\cdot\nu)^-
$$
minimizes \eqref{eq:energy} in every ball provided
$$
 (p-1)a^p=(q-1)b^q.
\eqid{eq:balance}
$$
We give a short variational proof in Section~\ref{subsec:planes}.
Thus, even when the free boundary is a hyperplane and the solution is
affine on either side, the gradient may jump. Lipschitz continuity is
therefore the best regularity one can expect in general.

There is a second difficulty, already implicit in \eqref{eq:balance}.
The slope on one side determines the slope on the other, yet both
may vanish. Indeed,
when $p=q=2$, the function $u(x)=x_1x_2$ is a minimizer and the
origin is a singular point of its nodal set. 

The possibility that both phases degenerate simultaneously marks
an important distinction between the problem under consideration
and the classical two-phase Bernoulli problem. For the foundations
of the variational theory of free boundaries we refer to the
seminal works \cite{AC,ACF}, and to \cite{C87,C89} for the
development of the Harnack approach to their regularity. Extensions
of the latter to the $p$-Laplacian setting may be found in
\cite{LN10,LN12}; see also the surveys \cite{DFS19,FLS22}.

A distinctive feature of free transmission problems is that the
law of diffusion itself changes as the solution crosses its zero
level. The regularity theory for such problems in discontinuous
media was investigated in \cite{AT}. More recently, considerable
attention has been devoted to fully nonlinear models
\cite{DF22,HPRS24,PS25,PS22} and to their parabolic counterparts
\cite{KSC26}. Of particular interest here are problems in which
the two diffusion laws differ even in their homogeneity; see
\cite{DSR18} for a limiting problem of this nature.

In their study of \eqref{eq:energy}, Colombo, Kim and Shahgholian
\cite{CKS} proved local H\"older continuity of minimizers and
derived the transmission law in the viscosity sense. They also established regularity of flat free boundaries and regularity almost everywhere
with respect to the natural flux measure. At the close of their
introduction they raised the question of whether minimizers are
locally Lipschitz. Subsequently, Kim and Shahgholian \cite{KS}
obtained any prescribed H\"older exponent below one for almost
minimizers, provided both $|p-q|$ and the error in the minimizing property
are sufficiently small.

We answer the question of Colombo, Kim and Shahgholian affirmatively
for the full range $1<p,q<\infty$. We also show that at \emph{every}
free boundary point a minimizer has a unique first-order expansion.
The estimate on the remainder is uniform as the slopes vanish.
It is this uniformity that gives H\"older continuity of the gradient
in each phase all the way up to the critical set.

\subsection{Main results}

Fix $1<m_0\le2\le M<\infty$. Throughout the paper $p,q\in[m_0,M]$,
$m=\min\{p,q\}$, and a constant is said to be universal if it depends
only on $n,m_0$ and $M$. We write $B_r(z)$ for the ball of radius
$r$ centered at $z$ and $B_r=B_r(0)$.

By a local minimizer we mean a function $u$ with
$$
 u^+\in W^{1,p}_{\loc}(\Omega),\qquad
 u^-\in W^{1,q}_{\loc}(\Omega),
$$
such that $\E_{p,q}(u;D)\le\E_{p,q}(v;D)$ whenever $D\Subset\Omega$
is a Lipschitz domain, $\E_{p,q}(v;D)<\infty$ and
$v-u\in W^{1,m}_0(D)$. We use the continuous representative given by
\cite[Theorem 1.2]{CKS} or, when $p=q$, by the classical theory of
$p$-harmonic functions.

Since the two phases scale differently, it is convenient to measure
their growth in the same units as the energy. Thus, writing
$p_+=p$ and $p_-=q$, we set
$$
 K_R(z):=\max_{\pm}\left(\frac{\sup_{B_R(z)}u^\pm}{R}\right)^{p_\pm},
 \qquad B_R(z)\Subset\Omega.
\eqid{eq:KR}
$$

\Needspace{6\baselineskip}
\begin{mainresult}[Optimal Lipschitz regularity]\label{thm:main}
Let $u$ be a local minimizer of \eqref{eq:energy}. For every
$B_R(z)\Subset\Omega$ there holds
$$
 \|Du^\pm\|_{L^\infty(B_{R/2}(z))}^{p_\pm}\le C K_R(z),
\eqid{eq:main-est}
$$
where $C$ is universal. In particular, $u$ is locally Lipschitz.
\end{mainresult}

We denote the free boundary by
$$
 \Gamma=\Gamma(u):=\partial\{u>0\}\cap\Omega
                  =\partial\{u<0\}\cap\Omega.
$$
Indeed, if $u\ge0$ in a ball, comparison with $u+t\varphi$, $t>0$,
for smooth nonnegative $\varphi$ compactly supported in the ball,
shows that $u$ is a $p$-supersolution there. By the strong minimum
principle $u$ is either positive or identically zero. The same
argument applies to $-u$ upon interchanging $p$ and $q$.

We call $\Pi_{a,b,\nu}$ a \emph{balanced two-plane function} if
$a,b\ge0$ satisfy \eqref{eq:balance}. This convention includes the
zero function.

\Needspace{9\baselineskip}
\begin{mainresult}[Structure of the free boundary]\label{thm:jets}
Let $u$ be a local minimizer of \eqref{eq:energy}. At each
$z\in\Gamma$ there is a unique balanced two-plane function
$\Pi_z=\Pi_{a_z,b_z,\nu_z}$ such that
$$
 \sup_{x\in B_r}|u^\pm(z+x)-\Pi_z^\pm(x)|
 \le C r\left[K_R(z)(r/R)^\eta\right]^{1/p_\pm}
\eqid{eq:jets}
$$
whenever $0<r\le R$ and $B_R(z)\Subset\Omega$. The regular set
$$
 \Gamma_{\rm reg}:=\{z\in\Gamma:\Pi_z\not\equiv0\}
$$
is relatively open and dense in $\Gamma$ and is locally a
$C^{1,\alpha}$ hypersurface. Both phases grow linearly at each of
its points. At every point $z$ of the critical set
$\Sigma:=\Gamma\setminus\Gamma_{\rm reg}$, $u$ is differentiable,
$Du(z)=0$ and
$$
 \|Du^\pm\|_{L^\infty(B_r(z))}^{p_\pm}
 \le C K_R(z)(r/R)^\eta,\qquad 0<r\le R/4.
\eqid{eq:critical}
$$
The constants $C,\eta,\alpha>0$ are universal.
\end{mainresult}

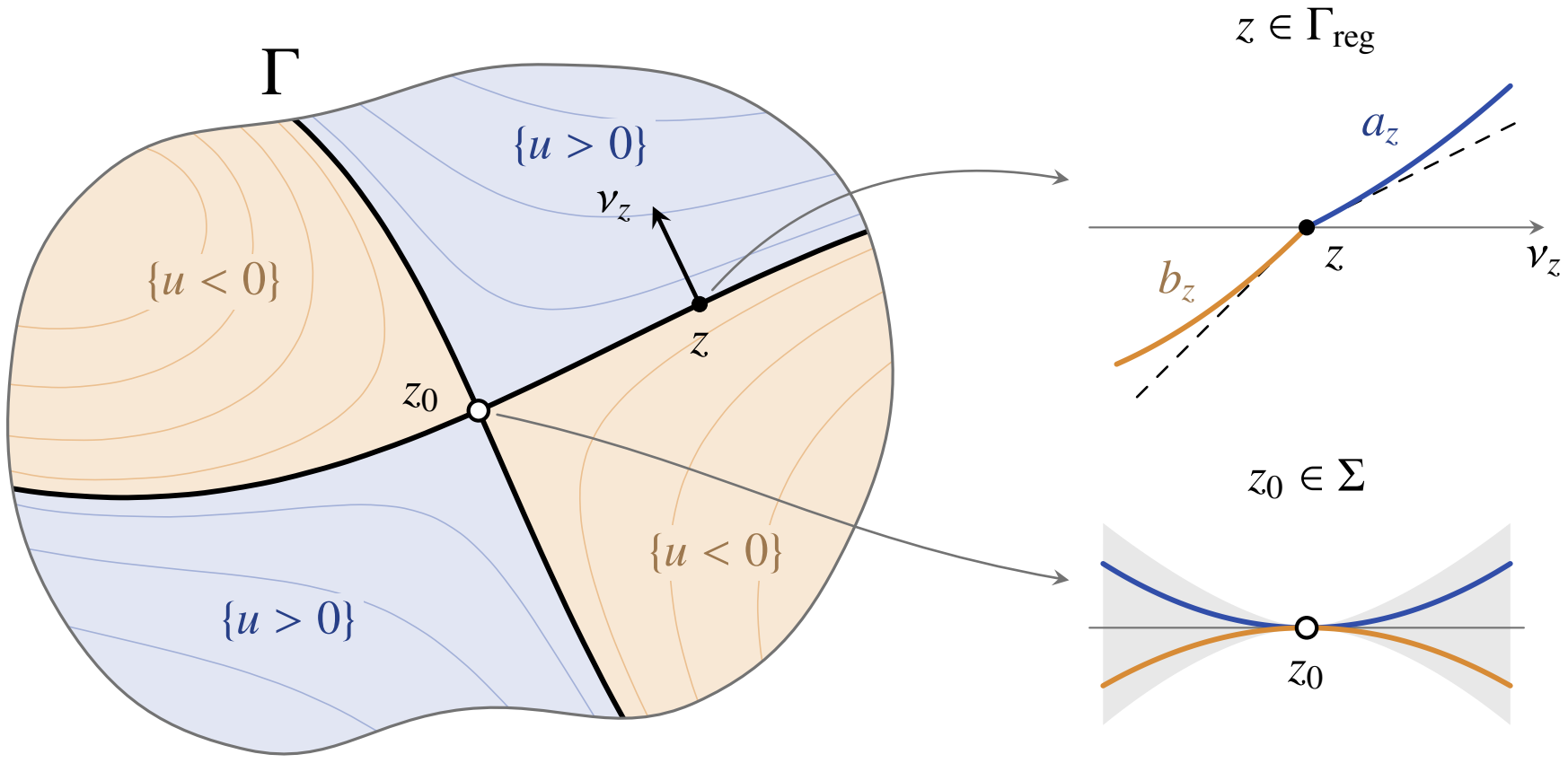
\begin{figure}[t]
\centering
\begin{tikzpicture}[
  >=stealth, line cap=round, line join=round, font=\small,
  declare function={
    turn=24;                               
    Ar=0.015; Ai=0.036; Br=0.002; Bi=-0.0105; 
    fx(\X,\Y)=\X+Ar*(\X*\X-\Y*\Y)-Ai*2*\X*\Y
       +Br*(\X*\X*\X-3*\X*\Y*\Y)-Bi*(3*\X*\X*\Y-\Y*\Y*\Y);
    fy(\X,\Y)=\Y+Ai*(\X*\X-\Y*\Y)+Ar*2*\X*\Y
       +Bi*(\X*\X*\X-3*\X*\Y*\Y)+Br*(3*\X*\X*\Y-\Y*\Y*\Y);
    gx(\X,\Y)=cos(turn)*fx(\X,\Y)-sin(turn)*fy(\X,\Y);
    gy(\X,\Y)=sin(turn)*fx(\X,\Y)+cos(turn)*fy(\X,\Y);
  }]
\colorlet{plus}{RoyalBlue!75!black}
\colorlet{minus}{BurntOrange!85!black}
\def\blob{plot[smooth cycle,tension=.75] coordinates
  {(-3.45,.25) (-2.75,1.75) (-1.1,2.2) (.5,2.55) (2.2,2.15) (3.0,.8)
   (2.75,-.9) (1.6,-2.15) (-.1,-2.2) (-1.7,-2.5) (-3.05,-1.55)}}
%
\begin{scope}
  \clip \blob;
  \fill[minus!16] (-5,-4) rectangle (5,4);
  \foreach \q in {0,180}
    \fill[plus!14] plot[smooth,domain=0:4.4,samples=11] ({gx(\x*cos(\q),0)},{gy(\x*cos(\q),0)})
      -- plot[smooth,domain=0:90,samples=11] ({gx(4.4*cos(\x+\q),4.4*sin(\x+\q))},{gy(4.4*cos(\x+\q),4.4*sin(\x+\q))})
      -- plot[smooth,domain=4.4:0,samples=11] ({gx(0,\x*cos(\q))},{gy(0,\x*cos(\q))}) -- cycle;
  \foreach \levelvalue in {.35,1.2,2.5,4.2} {
    \pgfmathsetmacro{\levelroot}{sqrt(\levelvalue)}
    \pgfmathsetmacro{\logrange}{ln(4.4/\levelroot)}
    \foreach \e in {1,-1} {
      \draw[plus!45,line width=.3pt] plot[smooth,domain=-\logrange:\logrange,samples=15]
        ({gx(\e*\levelroot*exp(\x),\e*\levelroot*exp(-\x))},{gy(\e*\levelroot*exp(\x),\e*\levelroot*exp(-\x))});
      \draw[minus!50,line width=.3pt] plot[smooth,domain=-\logrange:\logrange,samples=15]
        ({gx(\e*\levelroot*exp(\x),-\e*\levelroot*exp(-\x))},{gy(\e*\levelroot*exp(\x),-\e*\levelroot*exp(-\x))});
    }}
  \draw[line width=1.1pt] plot[smooth,domain=-4.4:4.4,samples=17] ({gx(\x,0)},{gy(\x,0)});
  \draw[line width=1.1pt] plot[smooth,domain=-4.4:4.4,samples=17] ({gx(0,\x)},{gy(0,\x)});
\end{scope}
\draw[black!55,line width=.6pt] \blob;
%
\coordinate (S) at (0,0);
\coordinate (Z) at ({gx(1.75,0)},{gy(1.75,0)});
\pgfmathsetmacro{\dirz}{90+atan2(gy(1.95,0)-gy(1.55,0),gx(1.95,0)-gx(1.55,0))}
\draw[->,line width=.9pt] (Z) -- ++(\dirz:.8) node[left=0pt] {$\nu_z$};
\fill (Z) circle (1.7pt) node[below=2pt] {$z$};
\filldraw[fill=white,line width=.8pt] (S) circle (2.1pt);
\node at (-.42,.1) {$z_0$};
\node[plus!80!black,fill=plus!14,inner sep=1.5pt] at (.75,1.95) {$\{u>0\}$};
\node[plus!80!black,fill=plus!14,inner sep=1.5pt] at (-1.4,-1.55) {$\{u>0\}$};
\node[minus!65!black,fill=minus!16,inner sep=1.5pt] at (-1.95,.95) {$\{u<0\}$};
\node[minus!65!black,fill=minus!16,inner sep=1.5pt] at (1.75,-1.05) {$\{u<0\}$};
\node at (-1.46,2.5) {{\Large $\Gamma$}};
%
\begin{scope}[shift={(6.1,1.35)}]
  \coordinate (I) at (-1.75,.35);
  \draw[->,black!55,line width=.4pt] (-1.6,0) -- (1.75,0) node[below,black] {$\nu_z$};
  \draw[dashed,line width=.5pt] (-1.25,-1.25) -- (0,0) -- (1.6,.8);
  \draw[plus,line width=1.1pt] plot[smooth,domain=0:1.5] (\x,{.5*\x+.13*\x*\x});
  \draw[minus,line width=1.1pt] plot[smooth,domain=-1.4:0] (\x,{\x+.2*\x*\x});
  \fill (0,0) circle (1.7pt) node[below right=0pt] {$z$};
  \node[plus!80!black] at (.55,.72) {$a_z$};
  \node[minus!65!black] at (-.95,-.4) {$b_z$};
  \node at (0,1.45) {$z\in\Gamma_{\rm reg}$};
\end{scope}
%
\begin{scope}[shift={(6.1,-1.6)}]
  \coordinate (J) at (-1.75,.35);
  \fill[black!9] plot[smooth,domain=0:1.5,samples=20] (\x,{.42*\x^1.5})
     -- plot[smooth,domain=1.5:0,samples=20] (\x,{-.36*\x^1.7}) -- cycle;
  \fill[black!9] plot[smooth,domain=0:1.5,samples=20] (-\x,{.42*\x^1.5})
     -- plot[smooth,domain=1.5:0,samples=20] (-\x,{-.36*\x^1.7}) -- cycle;
  \draw[black!55,line width=.4pt] (-1.6,0) -- (1.6,0);
  \draw[plus,line width=1.1pt] plot[smooth,domain=-1.5:1.5,samples=30] (\x,{.21*\x*\x});
  \draw[minus,line width=1.1pt] plot[smooth,domain=-1.5:1.5,samples=30] (\x,{-.19*\x*\x});
  \filldraw[fill=white,line width=.8pt] (0,0) circle (2.1pt);
  \node[below=3pt] at (0,0) {$z_0$};
  \node at (0,1.1) {$z_0\in\Sigma$};
\end{scope}
\draw[->,black!55,line width=.5pt,shorten <=4pt] (Z) to[out=48,in=170] (I);
\draw[->,black!55,line width=.5pt,shorten <=4pt] (S) to[out=-12,in=170] (J);
\end{tikzpicture}
\caption{Two possible first-order behaviors. At $z$ the dashed
lines give the one-sided tangents in the normal direction. At
$z_0$ the two bounds in \eqref{eq:jets} are superlinear. The lower
panel depicts restrictions along two different lines through $z_0$.}
\label{fig:structure}
\end{figure}

At a regular point, $\nu_z$ is the unit normal pointing into
$\{u>0\}$. When $\Pi_z\equiv0$ no direction is prescribed.
The two possibilities are illustrated in Figure~\ref{fig:structure}.
The size of the neighborhood on which the interface is a graph
naturally depends on the slopes; a lower bound is given in
Proposition~\ref{prop:geometry}.

One might expect the estimates for the gradient on either side to
deteriorate as the regularity radius shrinks. Our last theorem
shows that this is not the case.

\Needspace{9\baselineskip}
\begin{mainresult}[Regularity up to the free boundary]\label{thm:upto}
Let $u$ be a local minimizer of \eqref{eq:energy}. Each phase is
locally $C^{1,\sigma}$ up to the free boundary, in the sense of
Whitney. More precisely, for $B_R(x_0)\Subset\Omega$,
$$
 |Du^\pm(x)-Du^\pm(y)|\le C K_R(x_0)^{1/p_\pm}
       \left(\frac{|x-y|}{R}\right)^\sigma
\eqid{eq:upto}
$$
for all $x,y\in\overline{\{\pm u>0\}}\cap B_{R/8}(x_0)$, with
universal constants $C>0$ and $\sigma\in(0,1)$.
\end{mainresult}

Here the gradients on $\Gamma$ are the limits taken from the
respective phases. They are $a_z\nu_z$ and $-b_z\nu_z$ at regular
points and both vanish on $\Sigma$. The function $u^\pm$, together with this choice of gradient, admits
a $C^{1,\sigma}(\R^n)$ extension from the indicated portion of its
own closed phase.

For harmonic functions on either side of a given $C^{1,\alpha}$
interface, with a prescribed jump in the normal derivative, estimates
of this nature were obtained by Caffarelli, Soria-Carro and Stinga
\cite{CSCS}. Here the interface itself is unknown and the slopes
are coupled by \eqref{eq:balance}. No geometric assumption on
$\Gamma$ enters the estimate.

\subsection{Strategy of the proof}

Monotonicity formulae have been instrumental in the analysis of
two-phase free boundary problems. Particularly influential in the
development of the Lipschitz regularity theory have been the
monotonicity formula of Alt, Caffarelli and Friedman \cite{ACF}
and the almost monotonicity formula of Caffarelli, Jerison and
Kenig \cite{CJK}. Neither is available in the generality considered
here. The difficulty is already apparent in the linear setting.
Indeed, as the work of Soave and Terracini \cite{ST} illustrates,
even for two distinct quadratic forms the homogeneity dictated by
linear growth may no longer be compatible with monotonicity.

Our point of departure is a rather subtle feature of the
transmission law itself. To bring it to light, suppose for a
moment that the free boundary is smooth and that neither normal
derivative vanishes. Although the gradient may jump across the
interface, the transmission law \eqref{eq:balance} singles out
a quantity whose traces agree, namely,
$$
 \Pfun_u:=(p-1)|Du^+|^p+(q-1)|Du^-|^q.
\eqid{eq:Pfunction}
$$
There is, however, a further compatibility, considerably less
apparent. If $\nu$ denotes the unit normal pointing into the
positive phase and $H$ is the sum of the principal curvatures
with respect to $\nu$, the equations in the two phases yield
$$
 \frac{p-1}{p}\,\partial_\nu\Pfun_u\big|_+
 =-\Pfun_u H
 =\frac{q-1}{q}\,\partial_\nu\Pfun_u\big|_- .
$$
Thus, the very quantity which is transmitted continuously across
the free boundary also transmits its conormal derivative. This
observation suggests that $\Pfun_u$ might satisfy a single
differential inequality throughout the domain.

The difficulty, of course, is that at this stage we know neither
that the free boundary admits a normal nor that the gradient is
bounded. We are thus led to examine what remains of the preceding
calculation upon smoothing out the transition between the two
phases. For a general density $L(v,t)$, with $t=|Dv|$, consider
the auxiliary function
$$
 P=tL_t-L,
$$
a classical $P$-function in the sense of Payne and Philippin
\cite{PP80}. For $L=t^s$ one recovers precisely $(s-1)t^s$,
the expression appearing in \eqref{eq:Pfunction} in the
corresponding phase. The crucial observation is that, in computing
the normal derivative of $P$, all terms arising from the explicit
dependence of $L$ on $v$ cancel by virtue of the Euler equation.
The resulting differential identity yields estimates independent
of how rapidly the density changes from one power to the other.

It is this cancellation that ultimately accounts for the
Lipschitz regularity of minimizers. The argument, however, gives
considerably more. Upon passing to the limit, we find that
$\Pfun_u$ satisfies
$$
 \diver(\Bmat_u D\Pfun_u)\ge0
 \qquad\hbox{in }\Omega,
$$
in the sense of distributions, for a bounded, uniformly elliptic
matrix $\Bmat_u$. We emphasize that the inequality holds across
the \emph{entire zero set}, without any a priori information on
its geometry.

To appreciate the geometric consequences of this fact, consider
a ball centered at a free boundary point and normalize the
essential supremum of $\Pfun_u$ therein to be one. If this
supremum barely decreases upon passing to a smaller concentric
ball, the weak Harnack inequality applied to $1-\Pfun_u$ forces
$\Pfun_u$ to be close to one in measure. On the other hand,
the only minimizers vanishing at the center for which $\Pfun_u$
is identically one are balanced two-plane functions. By compactness,
the very obstruction to decay therefore brings the minimizer
within the scope of a flatness theorem. A related alternative
between decay and flatness lies at the heart of the planar
analysis of anisotropic two-phase problems by Caffarelli,
De Silva and Savin \cite{CDS}.

There remains, however, a delicate issue of uniformity. The scale
at which flatness first occurs may be arbitrarily small, as may
the slopes of the approximating planes. To address this difficulty,
we parametrize both slopes by the common value
$$
 \lambda=(p-1)a^p=(q-1)b^q.
$$
After normalizing the two phases by their respective slopes and
subtracting a suitable boundary term, the resulting integrands
have a common minimum. The linearized transmission law then
reveals that a single adjustment of $\lambda$ accounts for the
correction of both normal derivatives. This allows for a direct
variational proof of improvement of flatness, with estimates
uniform for $p,q$ in compact subsets of $(1,\infty)$.

Finally, the decay accumulated before the first regular scale
compensates for the smallness of that scale when the flatness
estimates are brought back to the original variables. Should
decay persist indefinitely, the gradient vanishes at a universal
power rate. In either event, we obtain a first-order expansion
whose remainder is controlled independently of the size of the
slopes. It is this uniformity that allows us to establish
H\"older continuity of the gradient in each phase all the way
up to the critical set.

\subsection{Organization of the paper}

In Section~\ref{sec:pfunction} we derive a differential identity for
the $P$-function and the estimates needed to pass to the limit.
In Section~\ref{sec:lipschitz} we prove Theorem~\ref{thm:main}
and establish the differential inequality for $\Pfun_u$ across
the zero set. Section~\ref{sec:free-boundary} is devoted to the variational
flatness estimate and the proof of Theorem~\ref{thm:jets}. We prove
Theorem~\ref{thm:upto} in Section~\ref{sec:upto} and identify the
phase measures in Section~\ref{sec:measures}. We conclude with a
remark on H\"older continuous media.

\section{A differential identity for the \texorpdfstring{$P$}{P}-function}\label{sec:pfunction}

\subsection{The geometry of the level surfaces}

Let $v$ be a smooth function and write $t=|Dv|$. At a regular point
of a level surface of $v$, we denote by $e=Dv/t$ its unit normal,
by $T=\Id-e\otimes e$ the orthogonal projection onto its tangent
space and by $H=\diver e$ its mean curvature, with the convention
adopted in the introduction. If $v$ is $s$-harmonic, one readily
verifies that
$$
(s-1)\partial_e t=-tH,\qquad
\frac{s-1}{s}\,\partial_e\bigl((s-1)t^s\bigr)=-(s-1)t^s H.
$$
In the smooth, nondegenerate configuration of the introduction,
$e$ approaches $\nu$ from both sides. Taking $s=p$ on one side
and $s=q$ on the other gives the asserted conormal identity. We
now allow the density to vary from one level surface to another.

Consider a smooth density $L=L(z,t)$, with $L(z,0)=L_t(z,0)=0$
and $L_t,L_{tt}>0$ for $t>0$, and suppose
$$
\diver(L_t(v,t)e)=L_z(v,t)+f
\eqid{EL}
$$
on $\{t>0\}$. Unless otherwise indicated, $L$ and its derivatives
are evaluated at $(v,t)$. The $P$-function associated with $L$ is
$$
 P:=tL_t-L.
$$
Its geometric meaning is particularly simple. As observed by
Pagani \cite{Pagani}, the energy-momentum tensor
$$
 \mathcal T:=Dv\otimes(L_t e)-L\Id
 \qquad\hbox{satisfies}\qquad
 \mathcal T e=P e .
$$
Thus $P=\langle\mathcal T e,e\rangle$ is the normal stress on
a regular level surface. The scalar formula for $P$, however, makes
sense even at a critical point, where it gives zero without any
choice of normal.

To distinguish the tangential and normal derivatives of $P$, set
$$
 B=\frac{P}{t^2L_{tt}}T+\frac{P}{tL_t}\,e\otimes e,
 \qquad G=\frac{P}{L_t}\,f e .
\eqid{eq:coefficients}
$$
With this choice, all derivatives of $L$ with respect to its
first argument cancel in the following identity.

\begin{lemma}\label{identity}
Denote by $\II=T(De)T$ the second fundamental form of the level
surfaces of $v$ and set $k=\partial_e e$. On $\{t>0\}$ there holds
$$
\diver(BDP-G)
 = t^2L_{tt}|k|^2+P|\II|^2+LH^2-tfH.
\eqid{identity-eq}
$$
\end{lemma}

\begin{proof}
It is convenient to compute the normal and tangential derivatives
of $P$ separately. Since $\partial_e v=t$, we have, by \eqref{EL},
$$
\partial_e P=t\bigl(\partial_e L_t-L_z\bigr)=t(f-L_tH).
$$
Notice that all derivatives of the density with respect to $z$
have disappeared. On the other hand, $TDv=0$ and $TDt=tk$, whence
$$
TDP=tL_{tt}TDt=t^2L_{tt}k.
$$
In particular, the choice of $B$ in \eqref{eq:coefficients} amounts to
writing these two identities as a single vector equation,
$$
BDP-G=P(k-He).
\eqid{eq:vector}
$$
Now $\diver k=\tr((De)^2)+\partial_e H$, whereas
$\diver(He)=H^2+\partial_e H$. Since $De=\II+k\otimes e$
and $\II=TD^2vT/t$ is symmetric, we obtain
$$
\diver(k-He)=|\II|^2-H^2.
$$
Taking the divergence in \eqref{eq:vector} and recalling that
$tL_t-P=L$ concludes the proof.
\end{proof}

For $L=t^s$ one has $B=s^{-1}(\Id+(s-2)e\otimes e)$. In particular,
when $s=2$ and $f=0$, \eqref{identity-eq} reduces to the familiar
identity $\frac12\Delta|Dv|^2=|D^2v|^2$ for harmonic functions.

\subsection{Local estimates for the \texorpdfstring{$P$}{P}-function}

Set $c_0=(m_0-1)/2$. For the estimates below we shall assume only that
$$
 c_0\le\frac{tL_{tt}}{L_t}\le M-1,
 \qquad t^m\le 2^{M/2}+L(z,t).
\eqid{structure}
$$
Integrating the logarithmic derivative of $L_t$ between
$\tau$ and $t$, $0<\tau<t$, gives
$$
 (\tau/t)^{M-1}\le L_t(z,\tau)/L_t(z,t)\le(\tau/t)^{c_0}.
$$
Integration in $\tau$ yields $1+c_0\le tL_t/L\le M$. Thus
$$
c_0 L\le P\le(M-1)L,\qquad
\frac{c_0}{(1+c_0)(M-1)}\Id\le B\le \frac1{c_0}\Id.
\eqid{ratios}
$$
Indeed, the normal eigenvalue
of $B$ is $1-L/(tL_t)$, while its tangential eigenvalue is the
quotient of the former by $tL_{tt}/L_t$.

\begin{proposition}\label{local}
Let $v$ be smooth in $D$ and satisfy \eqref{EL} on $\{|Dv|>0\}$,
with $|f|\le2$. Assume \eqref{structure} and set $P=0$ on
$\{Dv=0\}$. For concentric balls $B_a\Subset B_b\Subset D$, $b\le 1$, we have
$$
\sup_{B_a}P\le C(n,m_0,M,a,b)\left(1+\int_{B_b} L(v,|Dv|)\,dx\right).
\eqid{local-est}
$$
Moreover, for every $\zeta\in C_c^\infty(D)$,
$$
\int\zeta^2|DP|^2\le C\int\bigl(P^2|D\zeta|^2+\zeta^2t^2f^2\bigr),
\eqid{eq:cacc}
$$
where $C$ is universal.
\end{proposition}

\begin{proof}
Completing the square in $H$ in \eqref{identity-eq} gives
$$
 \diver(BDP-G)\ge-F,\qquad F:=\frac{t^2 f^2}{4L}
 \quad\hbox{on }\{P>0\}.
\eqid{high}
$$
On $\{t=0\}$ we set $B=\Id$ and $F=G=0$. The apparent singularity
of $F$ is harmless, for \eqref{ratios} and $P/L_t\le t$ give
$$
 PF+|G|^2\le C t^2f^2.
\eqid{eq:weighted}
$$
The factor $P$ in \eqref{eq:weighted} suggests testing
\eqref{high} with powers of $P$. For $\gamma\ge2$ and $\delta>0$
we use $\zeta^2(P^{\gamma-1}-\delta^{\gamma-1})^+$, whose support
is compactly contained in $\{P>0\}$. By ellipticity and Young's
inequality, letting $\delta\downarrow0$ we obtain
$$
\int\zeta^2 P^{\gamma-2}|DP|^2
 \le C\int P^\gamma|D\zeta|^2+
 C\int\zeta^2P^{\gamma-2}\bigl(|G|^2+PF\bigr).
\eqid{eq:powers}
$$
Here $DP=0$ on $\{Dv=0\}$, and the constant is independent of $\gamma$,
as the terms containing $DP$ are absorbed after division by $\gamma-1$.
For $\gamma=2$ this proves \eqref{eq:cacc}.

To conclude, put $W=\max\{1,P\}$. By \eqref{structure} and
\eqref{ratios} we have $t^m\le CW$ and hence, as $m>1$,
$$
 t^2f^2\le CW^{2/m}\le CW^2 .
$$
We infer from \eqref{eq:weighted}--\eqref{eq:powers} that
$$
\int |D(\zeta W^{\gamma/2})|^2
 \le C \gamma^2\int (\zeta^2+|D\zeta|^2)W^\gamma .
$$
The usual Moser iteration on $B_{2r}(y)\subset B_b$ gives
$$
\sup_{B_r(y)}W\le C\left(\avint_{B_{2r}(y)}W^2\right)^{1/2}.
$$
Indeed, after rescaling to the unit ball, one applies Sobolev's
inequality on balls decreasing geometrically to $B_{1/2}$, with
$\gamma=2\chi^k$, where $\chi=n/(n-2)$ for $n>2$ and $\chi=2$ for $n=2$.

To obtain the estimate in terms of the $L^1$ norm, let
$d(x)=\dist(x,\partial B_b)$ and choose a point $y$ at which
$d^nW$ attains its maximum. Taking $r=d(y)/4$, we have
$W\le2^nW(y)$ in $B_{2r}(y)$. The last estimate gives
$d(y)^n W(y)\le C\int_{B_b}W$, which proves \eqref{local-est}
in view of \eqref{ratios}.
\end{proof}

\section{Lipschitz regularity}\label{sec:lipschitz}

\subsection{Normalization}

We start by recalling a useful scaling property of the problem
\cite[Lemma 3.2]{CKS}. For $r,A>0$ the function
$$
u_{z,r,A}(x):=\frac{u^+(z+rx)}{r A^{1/p}}
             -\frac{u^-(z+rx)}{r A^{1/q}}
\eqid{eq:scale}
$$
is a local minimizer in the rescaled domain. Indeed, the change in the dependent variable is increasing and
bi-Lipschitz, and both terms in the energy are divided by $r^n A$.
The same normalization acts on the $P$-function by a single factor:
$$
\Pfun_{u_{z,r,A}}(x)=A^{-1}\Pfun_u(z+rx).
\eqid{eq:scaleS}
$$
Taking $r=R$ and $A=K_R(z)$, we reduce Theorem~\ref{thm:main} to
proving a universal gradient bound in $B_{1/2}$ for minimizers
satisfying $|u|\le1$ in $B_1$. The case $K_R(z)=0$ is immediate.

Throughout this section we work under this normalization and set
$D=B_{3/4}$. We shall use the elementary energy bound
$$
\E_{p,q}(u;D)\le C(n,M).
\eqid{initial}
$$
In fact, each $w=u^\pm$ is a nonnegative weak subsolution of the
$s$-Laplace equation, $s=p_\pm$, in the entire ball
\cite[Lemma 3.4]{CKS}. Testing with $\zeta^s w$, where $0\le\zeta\le1$
is compactly supported in $B_1$ and equals one on $D$, gives
$\int\zeta^s|Dw|^s\le s^s\int w^s|D\zeta|^s$, as desired.

\subsection{Approximation of the energy}\label{subsec:kinetic}

Assume for a moment that $p<q$. Interpolating between $t^p$ and
$t^q$ in a narrow strip about the zero level may already give
infinite energy at $u$: there is no reason for $Du^+$ to belong
to $L^q$ in that strip. We shall therefore retain the smaller power
at the zero level and make the transition entirely within the phase
of larger growth. We must also recover the particular minimizer with which we started,
since uniqueness for given boundary values is not assumed.

For $s\in\{p,q\}$ we seek smooth radial densities $\ell_{s,j}$, converging to $t^s$
on compact intervals, satisfying \eqref{structure} and agreeing,
up to additive constants, for large $t$ with
$$
 \ell_{m,j}(t):=(j^{-2}+t^2)^{m/2}-j^{-m}.
$$
It is simpler to truncate the logarithm of
$\ell_{s,j}'(t)/\ell_{m,j}'(t)$ than the density itself. Choose a smooth function $\psi$ equal to the identity on
$(-\infty,1]$, vanishing for large positive arguments, and such that
$$
 -c_0/M\le\psi'\le1,\qquad 0\le\psi(y)\le y\quad(y\ge0).
$$
One may, for instance, mollify with a small even kernel the function
which equals $y$ up to $2$, decreases with slope $-c_0/M$ until
it reaches zero and stays zero thereafter. Set $\psi_j(y)=j\psi(y/j)$
and prescribe
$$
\begin{aligned}
 z_{s,j}(t)&=\log(s/m)+\tfrac{s-m}{2}\log(j^{-2}+t^2),\\
 \ell_{s,j}'(t)&=\ell_{m,j}'(t)\exp\bigl(\psi_j(z_{s,j}(t))\bigr),
 \qquad \ell_{s,j}(0)=0 .
\end{aligned}
\eqid{power}
$$
On each bounded interval and for all sufficiently large $j$ the
truncation is inactive. There $\ell_{s,j}(t)=(j^{-2}+t^2)^{s/2}-j^{-s}$,
so convergence to $t^s$ is uniform on compact intervals and smooth
away from zero. For $s=m$ the two definitions agree.

We record two immediate consequences of the construction:
$$
\frac{t\ell_{s,j}''(t)}{\ell_{s,j}'(t)}
 =1+\bigl[m-2+(s-m)\psi_j'(z_{s,j}(t))\bigr]\frac{t^2}{j^{-2}+t^2}
 \in[c_0,M-1],
$$
and
$$
 t^m-2^{M/2}\le\ell_{s,j}(t)\le C(M)(1+t^s).
\eqid{dom}
$$
Indeed, the expression in brackets is at least $m-2-c_0$ and at
most $s-2$. For \eqref{dom}, observe that $\ell_{s,j}'\ge\ell_{m,j}'$ for
$t\ge1$, so that $\ell_{s,j}(t)\ge\ell_{m,j}(t)-\ell_{m,j}(1)$ there, and
that $\ell_{s,j}'(t)$ is bounded above by
$\max\{\ell_{m,j}'(t),st(j^{-2}+t^2)^{(s-2)/2}\}$. For fixed $s,j$ the
radial integrand is smooth also at the origin. Its Hessian has
eigenvalues $\ell_{s,j}''$ and $\ell_{s,j}'/t$, both comparable to
$(1+t^2)^{(m-2)/2}$, with constants which may depend on $s,j$.

Let $\theta$ be a smooth nondecreasing function which vanishes on
$(-\infty,0]$ and equals one on $[1,\infty)$. Define
$$
\begin{aligned}
 L_j(z,t)={}&\ell_{m,j}(t)+\theta(jz)\bigl(\ell_{p,j}(t)-\ell_{m,j}(t)\bigr)\\
             &\phantom{\ell_{m,j}(t)}+\theta(-jz)\bigl(\ell_{q,j}(t)-\ell_{m,j}(t)\bigr).
\end{aligned}
\eqid{mix}
$$
As a convex combination with weights independent of $t$, $L_j$
inherits \eqref{structure}. Indeed, after multiplication by $L_t$,
the differential inequalities there are linear. For fixed $j$ both
densities have the same derivative for sufficiently large $t$.
In particular, $(L_j)_z$ is bounded, though certainly not uniformly
in $j$. Finally, \eqref{dom} gives
$$
 L_j(u,|Du|)\le C(M)\bigl(1+|Du^+|^p+|Du^-|^q\bigr).
$$
Since $Du=0$ almost everywhere on $\{u=0\}$, where $L_j(0,0)=0$, dominated convergence
yields
$$
\int_D L_j(u,|Du|)\,dx\longrightarrow\E_{p,q}(u;D).
\eqid{recovery}
$$

\subsection{Proof of Theorem~\ref{thm:main}}\label{subsec:selection}

Let $h_j$ be smooth functions converging uniformly to $u$ on
$\overline D$, with $|h_j|\le1$. In the class $u+W^{1,m}_0(D)$
minimize
$$
J_j(w):=\int_D\left[L_j(w,|Dw|)+\tfrac12(w-h_j)^2\right]dx .
\eqid{selected}
$$
Truncation at $\pm1$ preserves the trace and does not increase $J_j$.
We may thus restrict a minimizing sequence to $|w|\le1$, even when
$W^{1,m}(D)$ does not embed into $L^2(D)$. The direct method gives
a minimizer $v_j$ with $|v_j|\le1$. By \eqref{initial} and the
majorant in the proof of \eqref{recovery}, $J_j(u)$ is uniformly
bounded. Moreover,
$$
 J_j(v_j)\le J_j(u)\longrightarrow\E_{p,q}(u;D).
\eqid{selectenergy}
$$
Notice that it is the \emph{value} of the penalization at $u$,
rather than its coefficient, which tends to zero. This simple
device will allow us to recover the prescribed minimizer.

The Euler equation for $v_j$ is \eqref{EL} with $L=L_j$ and
$f_j=v_j-h_j$. In particular, $|f_j|\le2$.

Let us justify the use of Lemma~\ref{identity}. At a fixed index
write $v=v_j$, $A(z,\xi)=D_\xi[L_j(z,|\xi|)]$ and
$b=(L_j)_z(v,|Dv|)+v-h_j$. Then $\diver A(v,Dv)=b$, with $b$
bounded. The derivative $A_z$ vanishes for large $|\xi|$ and is
$O_j(|\xi|)$ near zero. The eigenvalues of $A_\xi$ are comparable
to $(1+|\xi|^2)^{(m-2)/2}$. The interior regularity theorem for
scalar equations with $m$-growth \cite{Lie88,Tol84} therefore
gives $v\in C^{1,\gamma}_{\loc}(D)$ for some $\gamma>0$.
On compact subdomains the equation is now uniformly elliptic.
By the usual difference quotient argument $w=\partial_i v$ belongs
to $W^{1,2}_{\loc}(D)$ and satisfies
$$
 \diver(A_\xi Dw)=\diver(b e_i-A_z w).
$$
Schauder estimates and iteration give $v\in C^\infty(D)$.
None of the bounds in this paragraph need be uniform in $j$.

Write $t_j=|Dv_j|$ and $P_j=t_j(L_j)_t-L_j$. Since
$t_j^m\le C(1+P_j)$, Proposition~\ref{local} and \eqref{selectenergy}
yield
$$
 \sup_j\|Dv_j\|_{L^\infty(B_{1/2})}\le C(n,m_0,M).
\eqid{unif}
$$

Likewise, the gradients are uniformly bounded on compact subsets
of $D$. Since \eqref{structure} gives a global $W^{1,m}(D)$ bound and
$|v_j|\le1$, upon passing to a subsequence we may assume that $v_j\to v$
weakly in $W^{1,m}(D)$, strongly in $L^2(D)$ and locally uniformly in $D$.

For later use, let us carry out the lower semicontinuity argument
on an arbitrary measurable set $E\subset D$. We claim that
$$
\E_{p,q}(v;E)\le\liminf_j\int_E L_j(v_j,|Dv_j|)\,dx .
\eqid{liminf}
$$
In fact, on any compact subset of $\{v>0\}$, $v_j>1/j$ for all
large $j$. There $L_j(v_j,|Dv_j|)=|Dv_j|^p+o(1)$ uniformly.
By the local gradient bound, $Dv_j\rightharpoonup Dv$ in $L^p$
on this set. Weak lower semicontinuity gives the desired inequality
on the intersection of $E$ with this compact set. Arguing similarly
in $\{v<0\}$, adding the two estimates and exhausting both open
phases proves \eqref{liminf}, since $Dv=0$ a.e.\ on $\{v=0\}$.

In particular, $v$ has finite energy, and $v-u\in W^{1,m}_0(D)$, since
this space is weakly closed. Hence, by minimality, \eqref{liminf} and
\eqref{selectenergy},
$$
\E_{p,q}(u;D)+\tfrac12\|v-u\|_{L^2(D)}^2
 \le\liminf_j J_j(v_j)\le\E_{p,q}(u;D).
$$
Consequently $v=u$. Passing \eqref{unif} to the limit and undoing
the normalization \eqref{eq:scale} proves Theorem~\ref{thm:main}.
\hfill$\square$

\subsection{The differential inequality across the free boundary}

The preceding argument gives more than a gradient bound. On each
strict phase, at points where $Du\ne0$, define
$$
\Bmat_u=\frac1s\bigl(\Id+(s-2)e\otimes e\bigr),\qquad
e=\frac{Du}{|Du|},\qquad
s=\begin{cases}p&\text{in }\{u>0\},\\q&\text{in }\{u<0\}.\end{cases}
$$
Elsewhere set $\Bmat_u=\Id$. Thus $c_0M^{-1}\Id\le\Bmat_u\le\Id$.

\begin{proposition}\label{prop:subsolution}
Let $u$ be a local minimizer of \eqref{eq:energy}. Then the
$P$-function $\Pfun_u$ defined almost everywhere by
\eqref{eq:Pfunction} satisfies
$$
\Pfun_u\in W^{1,2}_{\loc}(\Omega)\cap L^\infty_{\loc}(\Omega),
\qquad \diver(\Bmat_uD\Pfun_u)\ge0
\eqid{eq:subsolution}
$$
in the sense of distributions in $\Omega$.
\end{proposition}

\begin{proof}
We work with the approximations just constructed, denoting by
$B_j,G_j,F_j$ the quantities in \eqref{eq:coefficients} and \eqref{high}
corresponding to $v_j$. Equality holds
in \eqref{liminf} for $E=D$, with an actual limit. Applying
\eqref{liminf} to $D\setminus E$ shows that the same is true for
every measurable $E\subset D$. In particular, on compact subdomains
of $\{u>0\}$ we have convergence of the $L^p$ norms of $Dv_j$,
and hence strong convergence by uniform convexity. The analogous
assertion holds in $\{u<0\}$. On the zero set we have instead
$$
\int_{\{u=0\}\cap D} P_j
 \le(M-1)\int_{\{u=0\}\cap D} L_j(v_j,|Dv_j|)\longrightarrow0.
$$
Thus, along a further subsequence, $P_j\to S:=\Pfun_u$ a.e.,
and $B_j\to\Bmat_u$ a.e.\ on $\{S>0\}$, by \eqref{power}
and \eqref{eq:coefficients}. By \eqref{eq:cacc} and the local bounds
on both $Dv_j$ and $P_j$, $P_j\rightharpoonup S$ in $W^{1,2}_{\loc}(D)$.

To pass to the limit we must allow for the fact that $B_j$ need
not converge on $\{S=0\}$. We first localize away from this set.
Fix
$\delta>0$ and take a smooth nondecreasing function $\chi_\delta$
which is zero on $(-\infty,\delta]$ and one on $[2\delta,\infty)$.
Test \eqref{high} with $\varphi\chi_\delta(P_j)$, where
$0\le\varphi\in C_c^\infty(D)$. Discarding the nonnegative
quadratic term we obtain
$$
\begin{aligned}
 \int\chi_\delta(P_j)B_jDP_j\cdot D\varphi
 &\le\int G_j\cdot D\bigl(\varphi\chi_\delta(P_j)\bigr)
      +\int F_j\varphi\chi_\delta(P_j)\\
 &=o(1).
\end{aligned}
$$
Indeed, $f_j=v_j-h_j\to0$ locally uniformly, so \eqref{eq:weighted}
gives $G_j\to0$ locally uniformly and $F_j\to0$ uniformly on the
support of the test. The gradients $DP_j$ are locally bounded in
$L^2$. On the left, $\chi_\delta(P_j)B_j$ converges strongly in
$L^2_{\loc}$ to $\chi_\delta(S)\Bmat_u$, including on $\{S=0\}$.
Hence
$$
\int\chi_\delta(S)\Bmat_u DS\cdot D\varphi\le0 .
$$
Letting $\delta\downarrow0$ proves the assertion, as $DS=0$ a.e.\
on $\{S=0\}$. Finally, \eqref{eq:scaleS} and the invariance of
$\Bmat_u$ under \eqref{eq:scale} remove the normalization.
\end{proof}

\section{Free boundary regularity}\label{sec:free-boundary}

\subsection{A variational approach to flatness}\label{subsec:planes}

Colombo, Kim and Shahgholian \cite{CKS} established regularity of
flat free boundaries by means of the viscosity theory developed
in \cite{LN10,LN12}. We shall need regularity near a nondegenerate
two-plane solution, with constants uniform as both exponents vary.
The Lipschitz estimate of Theorem~\ref{thm:main} allows for a direct
variational proof.

By \eqref{eq:balance}, a single parameter
$\lambda=(p-1)a^p=(q-1)b^q$ determines both slopes of a balanced
plane. For $\lambda>0$ write
$$
 a_s(\lambda):=\left(\frac{\lambda}{s-1}\right)^{1/s},\qquad
 \Pi_{\lambda,\nu}:=\Pi_{a_p(\lambda),a_q(\lambda),\nu}.
$$
Thus the $P$-function of $\Pi_{\lambda,\nu}$ is identically
$\lambda$ in both open half-spaces. Set $\Lambda=(m_0-1)^{-1}\ge1$.
Since $a_p(1),a_q(1)\le\Lambda$, the bound $\Pfun_v\le1$ implies
$|Dv|\le\Lambda$.
Given a minimizer $v$, set
$$
 w_\lambda:=\frac{v^+}{a_p(\lambda)}
             -\frac{v^-}{a_q(\lambda)}.
\eqid{eq:wlambda}
$$
This change of variables takes $\Pi_{\lambda,\nu}$ into $x\cdot\nu$.
It also brings the two integrands into a particularly convenient
form. In fact, divide the energy by $\lambda$, add the volume of
the domain and subtract the integral of
$$
 \partial_\nu\left(\frac{p}{p-1}w_\lambda^+
                   -\frac{q}{q-1}w_\lambda^-\right),
$$
which depends only on the boundary values. Hence $w=w_\lambda$
locally minimizes the functional
$$
 \int H_{s(w)}(Dw)\,dx,\qquad
 H_s(\xi):=\frac{|\xi|^s-s\,\xi\cdot\nu+s-1}{s-1},
\eqid{eq:calibration}
$$
where $s(w)=p$ on $\{w>0\}$ and $s(w)=q$ otherwise. The choice
at zero is immaterial, since $H_s(0)=1$. Both integrands are
nonnegative and vanish precisely at $\nu$. This proves, in
particular, the minimizing property of the balanced planes announced
in the introduction.

Write $\|g\|_{\underline L^2(B)}:=(\avint_B |g|^2)^{1/2}$.
We shall first improve the approximation in this norm. Although
$v$ vanishes at the origin, it will be convenient to allow a
translation of the approximating plane.

\begin{lemma}\label{lem:improve}
There are universal constants $\varepsilon_{\rm in}>0$, $0<\theta<1/4$
and $C<\infty$ with the following property. Let $v$ be a local
minimizer in $B_1$, $v(0)=0$ and $\|Dv\|_\infty\le\Lambda$. Suppose
$\lambda\in[1/2,2]$, $|\nu|=1$ and $c\in\R$ satisfy
$$
 \|w_\lambda-x\cdot\nu-c\|_{\underline L^2(B_1)}
       =\varepsilon\le\varepsilon_{\rm in} .
$$
There exist $\lambda'>0$, $|\nu'|=1$ and $c'\in\R$ such that
$$
\begin{gathered}
 |\lambda'-\lambda|+|\nu'-\nu|+|c'-c|\le C\varepsilon,\\
 \|w_{\lambda'}-x\cdot\nu'-c'\|_{\underline L^2(B_\theta)}
    \le\theta^{3/2}\varepsilon .
\end{gathered}
\eqid{eq:improve}
$$
\end{lemma}

\begin{proof}
By rotation take $\nu=e_n$. If $\varepsilon=0$ there is nothing
to prove. Consider a sequence as in the statement with
$\varepsilon_j\downarrow0$, $\varepsilon_j>0$. Write $w_j$ for
the transformed functions and, passing to a subsequence, let
$p_j\to p$, $q_j\to q$. Since $w_j(0)=0$ and the $w_j$ are
uniformly Lipschitz, $c_j\to0$ and $w_j\to x_n$ locally uniformly.
Our aim is to identify the equation satisfied in the limit by
$$
 h_j:=\frac{w_j-x_n-c_j}{\varepsilon_j}.
$$

\emph{Compactness.}
The common minimum in \eqref{eq:calibration} gives, for each $K\ge1$
and uniformly in $s\in[m_0,M]$,
$$
\begin{aligned}
 H_s(e_n+\xi)&\ge c_K|\xi|^2&&\hbox{if }|\xi|\le K,\\
 H_s(e_n+\xi)&\le C\bigl(|\xi|^2+|\xi|^M\bigr)&&\hbox{for all }\xi .
\end{aligned}
\eqid{eq:well}
$$
Indeed, near the minimum this follows by Taylor's formula; away
from it one uses strict convexity, compactness and the growth at
infinity. For $s<2$ one cannot expect a global quadratic lower bound.
Here a fixed $K$ suffices, since the $w_j$ are uniformly Lipschitz.

Put $g=w_j-x_n-c_j$. With $1/2\le r<R\le1$, compare
$w_j$ with $w_j-\zeta g$, where $\zeta=1$ in $B_r$, vanishes
near $\partial B_R$, $0\le\zeta\le1$ and $|D\zeta|\le C/(R-r)$. The competitor has
zero energy in $B_r$ for the functional \eqref{eq:calibration}.
As $g$ and $Dg$ are uniformly bounded, \eqref{eq:well} gives
$$
 E(r)\le C\bigl(E(R)-E(r)\bigr)
       +\frac{C}{(R-r)^M}\int_{B_1}|g|^2,\qquad
 E(r):=\int_{B_r}|Dg|^2.
$$
Moving $CE(r)$ to the left produces a coefficient $\gamma<1$
in front of $E(R)$. Iterating over radii tending to $1$ with
successive gaps in ratio $\tau\in(\gamma^{1/M},1)$ gives
$E(1/2)\le C\varepsilon_j^2$. Thus, along a subsequence,
$h_j\rightharpoonup h$ in $W^{1,2}(B_{1/2})$ and $h_j\to h$
strongly in $L^2(B_{1/2})$.

\emph{The tangential equation.}
There is a simple way of finding the equation for $h$ without
following the motion of the free boundaries. Indeed, use the inner variation
$x\mapsto x+t\varphi(x)e_n$ in \eqref{eq:calibration}, with
$\varphi\in C_c^\infty(B_{1/2})$. Each phase is transported along
with the function, and differentiation at $t=0$ gives
$$
 \int\left[\partial_n w_j\, DH_{s_j}(Dw_j)
              - H_{s_j}(Dw_j)e_n\right]\cdot D\varphi=0,
\eqid{eq:inner}
$$
where $s_j=p_j$ or $q_j$ according to the sign of $w_j$.
Since both $H_s$ and $DH_s$ vanish at $e_n$, the expression in
brackets equals
$$
 \varepsilon_j A_{s_j}Dh_j+O(\varepsilon_j^2|Dh_j|^2),
 \qquad
 A_s=D^2H_s(e_n)=\frac{s}{s-1}\bigl(\Id+(s-2)e_n\otimes e_n\bigr).
$$
The error is uniform, by Taylor's formula near $e_n$ and boundedness
of $Dw_j$ elsewhere. In particular, no second derivative of $H_s$
at the origin is needed. Dividing \eqref{eq:inner} by
$\varepsilon_j$ and passing to the limit, we conclude that
$$
 \diver(A(x_n)Dh)=0,\qquad
 A(x_n)=
 \begin{cases}
 A_p,&x_n>0,\\
 A_q,&x_n<0.
 \end{cases}
\eqid{eq:tangent}
$$
Indeed, the matrices are uniformly bounded and converge almost
everywhere, since the signs stabilize off $\{x_n=0\}$. The integrated remainder after
division is $O(\varepsilon_j)$.

\emph{Returning to the nonlinear problem.}
The solutions of \eqref{eq:tangent} admit a particularly simple
description. For $t>0$ set
$$
 U(x',t)=h(x',\sqrt{p-1}\,t),\qquad
 V(x',t)=h(x',-\sqrt{q-1}\,t).
$$
Both functions are harmonic in a universal half-ball and have
the same trace on $t=0$. Making the above changes of variables
in the weak formulation of \eqref{eq:tangent} shows that
$$
 \frac{p}{\sqrt{p-1}}U+\frac{q}{\sqrt{q-1}}V
$$
has zero Neumann data on $t=0$. Its even extension and the odd
extension of $U-V$ are therefore harmonic in the full ball.
Interior estimates for these two functions give
$$
 h(x)=d+\ell\cdot x'
       +\kappa\left(\frac{x_n^+}{p}-\frac{x_n^-}{q}\right)
       +O(|x|^2),
\eqid{eq:linearjet}
$$
with universal bounds on the coefficients and on the remainder.
In particular, $p\,\partial_n h(0^+)=q\,\partial_n h(0^-)=\kappa$.

A single change in $\lambda$ therefore corrects both normal
derivatives. Indeed, since $a_s(\lambda)$ is proportional to
$\lambda^{1/s}$, we need only take
$$
\lambda_j'=\lambda_j e^{\varepsilon_j\kappa},\qquad
\nu_j'=\frac{e_n+\varepsilon_j(\ell,0)}
             {|e_n+\varepsilon_j(\ell,0)|},\qquad
 c_j'=c_j+\varepsilon_j d .
$$
With the new parameter the transformed function becomes
$$
 \widetilde w_j=e^{-\varepsilon_j\kappa/p_j}w_j^+
                -e^{-\varepsilon_j\kappa/q_j}w_j^- .
$$
It follows that $(\widetilde w_j-x\cdot\nu_j'-c_j')/\varepsilon_j$
converges in $L^2(B_{1/2})$ to the remainder in
\eqref{eq:linearjet}. Choose $\theta$ universally small so that
$C\theta^2<\frac12\theta^{3/2}$. Then \eqref{eq:improve} holds
for all sufficiently large $j$, with a universal bound on the
change of parameters. This precludes a sequence of counterexamples
and proves the lemma.
\end{proof}

\Needspace{9\baselineskip}
\begin{proposition}[Regularity near a balanced plane]\label{lem:flat}
Let $v$ be a local minimizer in $B_1$, $v(0)=0$ and
$\|Dv\|_\infty\le\Lambda$. There exist universal constants
$\varepsilon_f,c_f,\beta>0$ such that, if
$$
 \|v-\Pi_{1,\nu}\|_{L^\infty(B_1)}\le\varepsilon_f ,
$$
then the zero set of $v$ is a $C^{1,\beta}$ graph in $B_{2c_f}$,
with the two strict phases on either side. At every zero $y$ in
$B_{2c_f}$ there are $\lambda_y\in[1/2,2]$ and a unit vector $\nu_y$
such that
$$
 \sup_{B_r}|v(y+x)-\Pi_{\lambda_y,\nu_y}(x)|
    \le C r^{1+\beta},\qquad 0<r\le c_f .
\eqid{eq:flatrem}
$$
\end{proposition}

\begin{proof}
At the origin start with $\lambda_0=1$, $\nu_0=\nu$
and translation $b_0=0$. Apply Lemma~\ref{lem:improve} successively to
$v_k(x)=v(\theta^k x)/\theta^k$. At step $k$ we use the affine
function $x\cdot\nu_k+b_k$; the new translation in
\eqref{eq:improve} is divided by $\theta$ to give $b_{k+1}$.
Denoting the normalized errors by $\varepsilon_k$, we obtain
$$
 \varepsilon_k\le\theta^{k/2}\varepsilon_0,\qquad
 |\lambda_{k+1}-\lambda_k|+|\nu_{k+1}-\nu_k|\le C\varepsilon_k,
$$
where $\varepsilon_0=\|w_1-x\cdot\nu\|_{\underline L^2(B_1)}
\le C\varepsilon_f$. Choosing $\varepsilon_f$ small ensures that
all the parameters $\lambda_k$ stay in $[1/2,2]$. Moreover,
$\lambda_k,\nu_k$ converge to limits $\lambda_*,\nu_*$ and
the tails are bounded by $C\theta^{k/2}\varepsilon_0$.

To dispose of the translations, recall that a uniformly Lipschitz
function of normalized $L^2$ norm $\varepsilon\le1$ on $B_1$ has
supremum norm at most $C\varepsilon^{2/(n+2)}$ on $B_{1/2}$.
This follows by averaging on balls of radius comparable to
$\varepsilon^{2/(n+2)}$. Apply this observation to the error at
step $k$ and evaluate at zero, where $v_k$ vanishes. It follows
that $|b_k|\le C\varepsilon_k^{2/(n+2)}$ and hence
$$
 \|v_k-\Pi_{\lambda_*,\nu_*}\|_{L^\infty(B_{1/2})}
       \le C\theta^{k/(n+2)}.
$$
Rescaling proves \eqref{eq:flatrem} at the origin with
$\beta=1/(n+2)$.

For any other zero $y\in B_{1/4}$ we start the same argument with
$2v(y+x/2)$ and the affine function $x\cdot\nu+2y\cdot\nu$.
The initial error is again bounded by $C\varepsilon_f$. Thus the
expansions hold uniformly and $|\nu_y-\nu|\le C\varepsilon_f$.
In particular, for any two nearby zeros $y,z$,
$$
 |(z-y)\cdot\nu_y|\le C|z-y|^{1+\beta}.
\eqid{eq:cone}
$$
Choose a small universal cylinder about the origin with axis $\nu$.
By \eqref{eq:cone}, reducing the cylinder and $\varepsilon_f$ if
necessary, $|(z-y)\cdot\nu|\le\frac12|z-y|$ for all its zeros.
Each line parallel to $\nu$ therefore meets the zero set at most
once. It meets it at least once, since $v$ has opposite signs on
the two bases by the original flatness assumption. The zero set is
thus a Lipschitz graph. Written in graph coordinates,
\eqref{eq:cone} gives a first-order Taylor expansion with uniform
remainder $O(|z-y|^{1+\beta})$. Comparing these affine approximations
on a ball of radius comparable to the distance between their
centers gives the $C^{1,\beta}$ estimate. We take $c_f$ so small
that $B_{2c_f}$ lies inside this cylinder.
\end{proof}

\subsection{Rigidity and decay of the \texorpdfstring{$P$}{P}-function}

We now use the differential inequality of Proposition~\ref{prop:subsolution}
to obtain the initial flatness required by Proposition~\ref{lem:flat}
whenever the $P$-function fails to decay. We begin with a compactness
lemma.

\begin{lemma}\label{lem:compactness}
Let $v_j$ be local minimizers in $B_1$ for exponents
$p_j\to p$, $q_j\to q$ in $[m_0,M]$. Assume that the $v_j$ are
uniformly Lipschitz and converge locally uniformly to $v$. Then
$$
 Dv_j^\pm\longrightarrow Dv^\pm
 \quad\hbox{and}\quad \Pfun_{v_j}\longrightarrow\Pfun_v
 \quad\hbox{in }L^r_{\loc}(B_1),\quad 1\le r<\infty.
$$
Moreover, $v$ minimizes $\E_{p,q}$ against compactly supported
Lipschitz perturbations.
\end{lemma}

\begin{proof}
Write $w_j=v_j^+$, $w=v^+$ and $A_s(\xi)=|\xi|^{s-2}\xi$.
For a nonnegative $\zeta\in C_c^\infty(B_1)$ set
$\delta_j=\sup_{\supp\zeta}|w_j-w|$. Then $\zeta(w_j-w+\delta_j)$ is an admissible
nonnegative test for the subsolution $w_j$ in the entire ball.
Consequently,
$$
 \int\zeta A_{p_j}(Dw_j)\cdot(Dw_j-Dw)
 \le 2\delta_j\int |A_{p_j}(Dw_j)||D\zeta|=o(1).
$$
The same integral with $A_{p_j}(Dw)$ in place of $A_{p_j}(Dw_j)$
tends to zero, since $A_{p_j}(Dw)\to A_p(Dw)$ strongly and
$Dw_j\rightharpoonup Dw$ weakly. Subtracting, we obtain
$$
 \int\zeta\bigl(A_{p_j}(Dw_j)-A_{p_j}(Dw)\bigr)\cdot(Dw_j-Dw)=o(1).
$$
For $|Dw_j-Dw|\ge\delta>0$ the scalar product is bounded below
by a positive constant, by strict monotonicity \cite{Lin19} and
compactness of the ranges of the gradients and exponents. Thus $Dw_j\to Dw$ locally in measure
and, by boundedness, in every finite local $L^r$ space. The same
proof applies to the negative parts. The convergence of the $P$-functions now follows directly from
\eqref{eq:Pfunction}.

For a fixed compactly supported Lipschitz perturbation $\phi$,
compare $v_j$ with $v_j+\phi$. The gradients of $v_j+\phi$ converge strongly
as well, and the signs stabilize wherever $v+\phi\ne0$.
On the remaining set $D(v+\phi)=0$ a.e. Hence both energies converge
on any ball compactly containing the support of $\phi$, proving
the minimizing property asserted above.
\end{proof}

\begin{lemma}[Rigidity]\label{lem:rigidity}
Let $v$ be Lipschitz in $B_1$ and minimize $\E_{p,q}$ against
compactly supported Lipschitz perturbations. If $v(0)=0$ and
$\Pfun_v=1$ a.e.\ in $B_1$, then $v=\Pi_{1,\nu}$ for some
unit vector $\nu$.
\end{lemma}

\begin{proof}
In each component of a strict phase $|Dv|=a_s(1)>0$ a.e., so the
$s$-Laplace equation reduces to the Laplace equation. Hence
$|D^2v|^2=\frac12\Delta|Dv|^2=0$ and $v$ is affine there.

Each component is therefore the intersection of $B_1$ with a
half-space. Indeed, a positive component on which $v=\ell$ is
both open and relatively closed in the set $B_1\cap\{\ell>0\}$, and similarly for a negative one. Only finitely many such components
can meet $B_{1/2}$, since each of them contains a ball of radius
$1/4$. Both signs occur arbitrarily close to the origin. Otherwise the
minimum principle argument of Section~1, which uses only smooth
perturbations, would give $v\equiv0$ in a neighborhood of the
origin, contrary to $\Pfun_v=1$ a.e. Consequently,
the origin belongs to the closure of a positive component and of
a negative one. The corresponding half-balls, being disjoint,
must be complementary.
\end{proof}

\Needspace{6\baselineskip}
\begin{proposition}[Decay or regularity]\label{prop:alternative}
There exist universal constants $0<\rho<1/4$ and $0<\vartheta<1$
with the following property. If $v$ is a local minimizer in $B_1$,
$0\in\Gamma(v)$ and $\esssup_{B_1}\Pfun_v\le1$, then either
$$
 \esssup_{B_\rho}\Pfun_v\le\vartheta
\eqid{eq:decay}
$$
or $\Gamma(v)$ is a $C^{1,\beta}$ graph in $B_{2\rho}$, with
nondegenerate expansions as in \eqref{eq:flatrem}. In the latter
case, for some $\lambda\in[1/2,2]$ and unit vector $\nu$,
$$
 \sup_{B_r}|v-\Pi_{\lambda,\nu}|\le C r^{1+\beta},
 \qquad 0<r\le1.
\eqid{eq:regular}
$$
\end{proposition}

\begin{proof}
Choose $\rho$ so small that Proposition~\ref{lem:flat}, applied to
$2v(x/2)$, gives the second conclusion whenever this rescaling is
within $\varepsilon_f$ of a plane $\Pi_{1,\nu}$. Here and below we
extend the estimate to $\rho\le r\le1$ by increasing the universal
constant, since $\Pfun_v\le1$ implies $|Dv|\le\Lambda$.

If the assertion were false, we could find minimizers $v_j$ for
which this flatness fails in every direction and yet
$$
 0\le S_j:=\Pfun_{v_j}\le1,\qquad
 \esssup_{B_\rho} S_j\longrightarrow1.
$$
By Proposition~\ref{prop:subsolution}, $1-S_j$ is a nonnegative
supersolution of a uniformly elliptic equation. The weak Harnack
inequality \cite[Chapter 8]{GT} gives, for some universal $\kappa>0$,
$$
 \left(\avint_{B_{1/2}}(1-S_j)^\kappa\right)^{1/\kappa}
 \le C\essinf_{B_{1/4}}(1-S_j)
 \le C\left(1-\esssup_{B_\rho}S_j\right)\longrightarrow0.
$$
In particular $S_j\to1$ in measure in $B_{1/2}$. Passing to a
subsequence, both exponents converge, and so do the $v_j$ locally
uniformly in $B_1$, since $v_j(0)=0$ and $|Dv_j|\le\Lambda$.
By Lemma~\ref{lem:compactness} the limit $v$ minimizes against
compactly supported Lipschitz perturbations and $\Pfun_v=1$ a.e.\
in $B_{1/2}$. Lemma~\ref{lem:rigidity}, rescaled to that ball,
gives $v=\Pi_{1,\nu}$ there for the limiting exponents.
As $a_s(1)$ depends continuously on $s$, the functions $2v_j(x/2)$
are uniformly close in $B_1$ to the corresponding planes for their
own exponents. This is a contradiction.
\end{proof}

\Needspace{5\baselineskip}
\subsection{The first regular scale}

\begin{proof}[Proof of Theorem~\ref{thm:jets}]
Fix $z\in\Gamma$ and $B_R(z)\Subset\Omega$. Write $R_0=R/2$ and
$$
 S(r):=\esssup_{B_r(z)}\Pfun_u,\qquad r_k:=\rho^kR_0.
$$
Since $z\in\Gamma$, $S(r)>0$ for $0<r\le R_0$. Also,
$S(R_0)\le C K_R(z)$ by Theorem~\ref{thm:main}.

Apply Proposition~\ref{prop:alternative} to $u_{z,r_k,S(r_k)}$.
By \eqref{eq:scaleS} the first alternative reads
$$
 S(r_{k+1})\le\vartheta S(r_k).
$$
Let $r_*$ be the first radius $r_k$ at which this inequality fails.
If it never fails, put $r_*=0$. Choose
$$
 \eta=\min\left\{m_0\beta,\frac{\log\vartheta}{\log\rho}\right\}>0.
$$
By construction, $S(r_k)\le S(R_0)(r_k/R_0)^\eta$ up to and
including the stopping radius. By monotonicity between successive
radii,
$$
 S(r)\le C K_R(z)(r/R)^\eta,\qquad r_*\le r\le R_0,\quad r>0.
\eqid{eq:until}
$$

If $r_*=0$, \eqref{eq:until} gives \eqref{eq:critical} and, since
$u(z)=0$, also \eqref{eq:jets} for $r\le R_0$ with $\Pi_z\equiv0$.
Suppose now that $r_*>0$. At this scale \eqref{eq:regular} holds. Undoing the
normalization we obtain a balanced plane $\Pi_z=\Pi_{\lambda_z,\nu_z}$
with
$$
 \tfrac12 S(r_*)\le\lambda_z\le2S(r_*).
\eqid{eq:stoplambda}
$$
For either sign and $s=p_\pm$, the estimate reads
$$
 \left(\frac{\sup_{x\in B_r}|u^\pm(z+x)-\Pi_z^\pm(x)|}{r}\right)^s
 \le C S(r_*)(r/r_*)^{s\beta},\qquad 0<r\le r_* .
$$
Since $s\beta\ge\eta$, \eqref{eq:until} bounds the right-hand
side by $C K_R(z)(r/R)^\eta$. For $r_*\le r\le R_0$ the left-hand
side is bounded directly by $C(S(r)+\lambda_z)\le C S(r)$.
Thus the same estimate holds on either side of the stopping radius.
In either case the estimate for $R_0\le r\le R$ follows at once
from \eqref{eq:KR} and the bound on the slopes of $\Pi_z$.

This proves \eqref{eq:jets}. Uniqueness follows from homogeneity:
two candidates differ by $o(r)$ in $B_r$ and must therefore agree.
In particular, whether or not the procedure stops is a property of
$z$, independent of the initial radius. At a point where it stops,
the graph and the nonzero expansions at neighboring zeros furnished
by Proposition~\ref{prop:alternative} show that $\Gamma_{\rm reg}$
is relatively open and locally of class $C^{1,\beta}$.

It remains to verify density. A point admitting an interior tangent
ball from either phase is regular. Indeed, compare the corresponding
phase in the outer half of the ball with the radial $s$-harmonic
function which is zero on the outer sphere and equals the minimum
of the phase on the inner sphere. Its nonzero normal derivative
excludes the zero expansion. Given $z\in\Gamma$,
take $x\in\{u>0\}$ arbitrarily close to $z$ and let $y$ be a nearest
zero of $u$. The ball $B_{|x-y|}(x)$ is tangent at $y$ and
$|y-z|\le2|x-z|$. This proves density and completes the proof,
with $\alpha=\beta$.
\end{proof}

\begin{proposition}[Nondegeneracy and the regularity radius]\label{prop:geometry}
For every $z\in\Gamma$ and $B_R(z)\Subset\Omega$,
$$
 \lim_{r\downarrow0}\frac{\sup_{B_r(z)}u^+}{r}=a_z,\qquad
 \lim_{r\downarrow0}\frac{\sup_{B_r(z)}u^-}{r}=b_z.
$$
In particular, either limit is positive if and only if $z$ is
regular. At such a point let $\lambda_z=(p-1)a_z^p=(q-1)b_z^q$.
There is a universal $c>0$ such that, for
$$
 r_z=cR\min\left\{1,\left(\frac{\lambda_z}{K_R(z)}\right)^{1/\eta}
             \right\},
$$
the free boundary is a $C^{1,\alpha}$ graph in $B_{r_z}(z)$ and
$$
 \tfrac12 a_zr\le\sup_{B_r(z)}u^+\le\tfrac32 a_zr,\qquad
 \tfrac12 b_zr\le\sup_{B_r(z)}u^-\le\tfrac32 b_zr
$$
for all $0<r\le r_z$. In a possibly smaller neighborhood,
$u^\pm$ is comparable to the distance to $\Gamma$ in its own phase,
with constants depending on the point.
\end{proposition}

\begin{proof}
The limits follow from \eqref{eq:jets}. For the quantitative
assertions, recall that $\Gamma$ is a graph in $B_{2\rho r_*}(z)$.
By \eqref{eq:until} and \eqref{eq:stoplambda},
$$
 \lambda_z\le C K_R(z)(r_*/R)^\eta.
$$
Hence $r_z\le\rho r_*$ if $c$ is sufficiently small. Decreasing
$c$ once more, the errors in \eqref{eq:jets} are at most $a_zr/2$
and $b_zr/2$, respectively, for $r\le r_z$. Finally, on a smaller
graph patch the gradients extend continuously up to the boundary
from each side by \cite{Lie88}. Their normal components are nonzero
at $z$, which gives the asserted comparison along transverse segments.
\end{proof}

\section{Regularity up to the interface}\label{sec:upto}

The difficulty here is that the regularity radius in
Proposition~\ref{prop:geometry} may tend to zero. We shall use instead
a simple geometric fact. If $x$ lies in the positive phase and $z$
is a nearest free boundary point, with $|x-z|<\dist(x,\partial\Omega)$,
then $B_{|x-z|}(x)$ is tangent at $z$. Thus $z$ is regular and $x-z=|x-z|\nu_z$. In particular,
the positive part of the approximating plane at $z$ is affine
throughout this ball.

We shall need interior gradient estimates for $s$-harmonic functions
which are uniform in $s$. They follow from Theorem~\ref{thm:jets}
itself, applied with equal exponents.

\begin{lemma}\label{lem:uniform}
Let $h$ be a bounded $s$-harmonic function in $B_1$, $m_0\le s\le M$,
and set $\gamma=\eta/M$. There is a universal $C>0$ such that
$$
 \|h\|_{C^{1,\gamma}(B_{3/4})}\le C\|h\|_{L^\infty(B_1)}.
$$
\end{lemma}

\begin{proof}
By homogeneity we may assume $\|h\|_\infty\le1$. For fixed $s$, $h$ is
of class $C^1$ by \cite[Theorem 1]{Tol84}, and
Theorem~\ref{thm:main}, with $p=q=s$, gives $|Dh|\le C$ in $B_{3/4}$.

Let $x\in B_{3/4}$ and assume first that $h$ is not constant near $x$.
The function $h-h(x)$ is a local minimizer of $\E_{s,s}$ and, by the
strong minimum principle, $x$ belongs to its free boundary. As $p=q$,
the slopes in \eqref{eq:balance} coincide, and the corresponding
two-plane function is linear. Theorem~\ref{thm:jets} with $R=1/8$
therefore gives
$$
 |h(x+y)-h(x)-Dh(x)\cdot y|\le C|y|^{1+\gamma},\qquad |y|\le1/8 .
$$
If $x'$ is another such point and $r=|x-x'|\le1/16$, we compare the
two expansions in $B_r(x')$ and obtain $|Dh(x)-Dh(x')|\le Cr^\gamma$.
For $r>1/16$ this follows from the bound for $Dh$.

If $h$ is constant near $x$, let $\bar x$ be the first point of the
segment $[x,x']$ near which $h$ is not constant. Then $Dh(\bar x)=0=Dh(x)$,
by continuity, and we may replace $x$ by $\bar x$. The same applies to $x'$.
If there is no such point, $Dh(x)=Dh(x')=0$.
\end{proof}

To pass from the boundary expansion to an interior gradient estimate
one would like to subtract this affine function, as in the harmonic
case \cite{CSCS}. Although the difference need no longer be
$p$-harmonic, the following observation gives precisely the estimate
one needs.

\begin{lemma}\label{lem:interior}
Let $h$ be $s$-harmonic in $B_1$, $m_0\le s\le M$. For any affine
function $\ell$,
$$
 \|Dh-D\ell\|_{C^{0,\gamma}(B_{1/2})}
 \le C\|h-\ell\|_{L^\infty(B_1)}
\eqid{eq:affine}
$$
where $\gamma=\eta/M$ is as in Lemma~\ref{lem:uniform} and $C>0$ is universal.
\end{lemma}

\begin{proof}
Write $a=|D\ell|$ and $E=\|h-\ell\|_\infty$. If $a\le NE$, Lemma~\ref{lem:uniform}, applied to $h-\ell(0)$, gives \eqref{eq:affine} with a constant depending on $N$.
Suppose then that $a>NE$. Set
$$
 w=\frac{h-\ell(0)}a,\qquad \nu=\frac{D\ell}a,\qquad
 g=w-x\cdot\nu .
$$
Thus $\|g\|_\infty\le E/a<1/N$, whereas
$\|w\|_{C^{1,\gamma}(B_{3/4})}\le C$ by the same lemma.
By interpolation, $|Dg|\le1/2$ in $B_{2/3}$ once $N$ is chosen
universally large. With $A_s(\xi)=|\xi|^{s-2}\xi$, we have
$$
 \diver(\mathcal A Dg)=0,\qquad
 \mathcal A(x)=\int_0^1 DA_s(\nu+tDg(x))\,dt.
$$
The segment in this integral stays in $1/2\le|\xi|\le3/2$.
Hence $\mathcal A$ is uniformly elliptic with universally bounded
$C^{0,\gamma}$ norm. The interior Schauder estimate
\cite[Theorem 8.32]{GT} gives
$\|Dg\|_{C^{0,\gamma}(B_{1/2})}\le C E/a$, as desired.
\end{proof}

\begin{proof}[Proof of Theorem~\ref{thm:upto}]
By \eqref{eq:scale} and symmetry we may assume $x_0=0$, $R=1$,
$|u|\le1$ in $B_1$ and restrict attention to $u^+$. Put
$\tau=\eta/p$ and write $G_z=a_z\nu_z$ on $\Gamma_{\rm reg}$,
$G_z=0$ on $\Sigma$. By Theorem~\ref{thm:jets}, for
$z\in\Gamma\cap B_{1/4}$,
$$
 \big|u^+(y)-(G_z\cdot(y-z))^+\big|\le C|y-z|^{1+\tau},
 \qquad |y-z|\le1/2 .
\eqid{eq:onejet}
$$

\emph{Comparison of the boundary expansions.}
Let $z,z'\in\Gamma\cap B_{1/4}$, $r=|z-z'|\le1/4$. For every unit
vector $e$, applying \eqref{eq:onejet} at the two centers gives
$$
\begin{aligned}
 r(G_z\cdot e)^+
 &\le u^+(z+re)+Cr^{1+\tau}\\
 &\le (G_{z'}\cdot(z-z'))^++r(G_{z'}\cdot e)^++Cr^{1+\tau}\\
 &\le r(G_{z'}\cdot e)^++Cr^{1+\tau},
\end{aligned}
$$
since $u(z)=0$. Interchange $z,z'$ and use both $e$ and $-e$.
We obtain
$$
 |G_z-G_{z'}|\le Cr^\tau,\qquad
 |G_z\cdot(z'-z)|\le Cr^{1+\tau}.
\eqid{eq:field}
$$
Indeed, \eqref{eq:onejet} bounds the positive part of the last
scalar product; interchanging the centers and using the first
estimate bounds its negative part.

\emph{Passage to the interior.}
For $x\in\{u>0\}\cap B_{1/8}$ let $d=\dist(x,\Gamma)$. If $d\le1/8$,
take a nearest point $z\in\Gamma$. By the observation at the
beginning of this section, \eqref{eq:onejet} gives
$$
 \sup_{B_d(x)}|u-G_z\cdot(\,\cdot-z)|\le C d^{1+\tau}.
$$
Rescaling Lemma~\ref{lem:interior} we infer
$$
 |Du(x)-G_z|+d^\gamma[Du]_{C^{0,\gamma}(B_{d/2}(x))}
 \le C d^\tau.
\eqid{eq:nearest}
$$

Define $Du^+(z)=G_z$ on $\Gamma$ and set $\sigma=\gamma=\eta/M$.
We claim that for $x,y\in\overline{\{u>0\}}\cap B_{1/8}$, $r=|x-y|$,
$$
 r|Du^+(x)-Du^+(y)|
 +|u^+(y)-u^+(x)-Du^+(x)\cdot(y-x)|\le C r^{1+\sigma}.
\eqid{eq:whitney}
$$
It suffices to consider $0<r<1/32$, by Theorem~\ref{thm:main}
and the bound $|G_z|\le C$. We may suppose $d_x\ge d_y$, where
$d_x,d_y$ denote distances to $\Gamma$, since reversing the order
costs at most the first term on the left.

If $2r<d_x\le1/8$, the oscillation of $Du$ along the segment
$[x,y]$ is bounded by $C d_x^\tau(r/d_x)^\gamma\le C r^\sigma$
by \eqref{eq:nearest}. If $d_x>1/8$, the ordinary interior estimate
in $B_{1/8}(x)$ gives the same conclusion. Integration along the
segment proves \eqref{eq:whitney} in either case.

Finally, if $d_x\le2r$, let $z_x,z_y$ be nearest boundary points,
so $|z_x-z_y|\le5r$. For $\xi=x,y$ we have
$$
 Du^+(\xi)=G_{z_\xi}+O(r^\tau),\qquad
 u^+(\xi)=G_{z_\xi}\cdot(\xi-z_\xi)+O(r^{1+\tau}).
$$
These formulas are exact at boundary points. By \eqref{eq:field}
we may use $z_x$ in both formulas for $y$ with errors of the same
order. Subtraction proves \eqref{eq:whitney}.

The estimates extend by continuity to the closure of the set in
question. Whitney's extension theorem \cite[Chapter VI]{Stein} and
rescaling complete the proof.
\end{proof}

We can now identify the continuous representative of $\Pfun_u$.
On the closure of each phase take $(p_\pm-1)|Du^\pm|^{p_\pm}$,
with the gradient understood as in Theorem~\ref{thm:upto}. On
$\Gamma$ these prescriptions give the same value,
$$
 \Pfun_u(z)=(p-1)a_z^p=(q-1)b_z^q,
$$
which vanishes on $\Sigma$. Set $\Pfun_u=0$ in the interior of
$\{u=0\}$. This agrees almost everywhere with
\eqref{eq:Pfunction}, since $\Gamma_{\rm reg}$ has Lebesgue
measure zero. For $x,y\in B_{R/8}(x_0)$ in the closure of the same
phase, Theorems~\ref{thm:main} and~\ref{thm:upto} give
$$
 |\Pfun_u(x)-\Pfun_u(y)|
 \le C K_R(x_0)(|x-y|/R)^\sigma .
$$
If $x$ and $y$ lie in opposite phases, split the segment $[x,y]$
at a point of $\Gamma$. If $x$ lies in the interior of the zero set
and $y$ in the closure of either phase, the first point of $\Gamma$ on $[x,y]$
belongs to $\Sigma$, since near a regular point the zero set is a
graph. The estimate follows in this case as well, since $\Pfun_u$
vanishes both at $x$ and at that first point of contact.

\section{The phase measures}\label{sec:measures}

We conclude with a consequence of the uniformity of the expansions in
Theorem~\ref{thm:jets}. It gives, in particular, another proof of the
almost everywhere regularity assertion in \cite[Theorem 1.5]{CKS}.
The argument is the same for all $1<p,q<\infty$.

\begin{corollary}\label{cor:flux}
The distributions
$$
\mu_+=\diver(|Du^+|^{p-2}Du^+),\qquad
\mu_-=\diver(|Du^-|^{q-2}Du^-)
$$
are nonnegative Radon measures with support $\Gamma$. Moreover,
$$
\mu_+=a_z^{p-1}\,\mathcal H^{n-1}\!\restriction\Gamma_{\rm reg},
\qquad
\mu_-=b_z^{q-1}\,\mathcal H^{n-1}\!\restriction\Gamma_{\rm reg}.
$$
In particular, neither measure charges $\Sigma$.
\end{corollary}

\begin{proof}
Write $\mu=\mu_+$, the other case following by symmetry.
The subsolution property of $u^+$ gives positivity and the phase
equation gives $\supp\mu\subset\Gamma$. If $\mu$ vanished in a ball
centered on $\Gamma$, then $u^+$ would be $p$-harmonic there and
vanish at the center, contrary to the strong minimum principle.
On $\Gamma_{\rm reg}$ the formula follows by integration by parts,
in view of Theorem~\ref{thm:upto}.

Suppose that $\mu(\Sigma)>0$. By differentiation of measures we can
choose $z\in\Sigma$ such that
$$
 \frac{\mu(B_r(z)\setminus\Sigma)}{\mu(B_r(z))}\longrightarrow0,
 \qquad \limsup_{r\downarrow0}\frac{|B_r|}{\mu(B_r(z))}<\infty.
\eqid{eq:density}
$$
Here one differentiates $\mu\!\restriction(\Omega\setminus\Sigma)$
and Lebesgue measure with respect to $\mu$. Testing with a cutoff
supported in $B_{r/2}(z)$, equal to one on $B_{r/4}(z)$, and using
Theorem~\ref{thm:main}, we obtain
$$
 \mu(B_{r/4}(z))\le C r^{n-1}K_r(z)^{1-1/p}.
$$
Thus $K_r(z)\ge c_z r^{p/(p-1)}$ for all small $r$. In particular,
for some $r_j\downarrow0$,
$$
 K_{r_j/8}(z)\ge 8^{-2p/(p-1)}K_{r_j}(z);
$$
otherwise iteration would contradict this lower bound.

Consider $v_j=u_{z,r_j,K_{r_j}(z)}$. We have $|v_j|\le1$ in $B_1$,
and the preceding choice of radii ensures that $K_{1/8}(0)$ for
$v_j$ is bounded away from zero. By Theorem~\ref{thm:main} and
Lemma~\ref{lem:compactness}, a subsequence converges locally uniformly
in $B_{1/2}$ to a Lipschitz function $v$, and the corresponding
positive phase measures $\mu_j$ converge in distributions to
$\mu_v=\diver(|Dv^+|^{p-2}Dv^+)$ there.

Since $v(0)=0$ and $v$ is nontrivial in $B_{1/8}$, both signs occur
in that ball by the minimum principle used in the proof of
Lemma~\ref{lem:rigidity}. Take $x\in B_{1/8}$ with $v(x)>0$ and let
$y$ be a nearest zero. Then $y\in B_{1/4}$ and the tangent ball
at $y$ gives $\sup_{B_t(y)}v^+\ge c_y t$ for all small $t$.
Consequently no sequence of critical points of $v_j$ can converge
to $y$: applying \eqref{eq:jets} at such points with outer radius $1/2$
and passing to the limit would give
$\sup_{B_t(y)}v^+\le C t^{1+\eta/p}$.

There is therefore a ball $U\Subset B_{1/4}$ about $y$ free of
critical points of $v_j$ for all large $j$. By the support argument
above, $\mu_v(U)>0$. On the other hand,
$$
 \mu_j(E)=r_j^{1-n}K_{r_j}(z)^{1/p-1}\mu(z+r_jE).
$$
Since $\mu_j(B_{1/4})\le C$ by the cutoff estimate, the first limit in
\eqref{eq:density} gives $\mu_j(U)\to0$. Testing against nonnegative
functions in $C_c^\infty(U)$ contradicts $\mu_v(U)>0$.
\end{proof}

The conclusion $\mu_\pm(\Sigma)=0$ concerns the phase measures.
It does not imply that $\mathcal H^{n-1}(\Sigma)=0$.

\begin{remark}[H\"older continuous media]\label{rem:media}
In connection with the free transmission problems studied in
\cite{AT}, it is natural to ask to what extent the preceding
arguments apply to integrands of the form
$$
 F_\pm(x,\xi)=\langle A_\pm(x)\xi,\xi\rangle|\xi|^{p_\pm-2},
$$
where $A_\pm$ are symmetric, uniformly elliptic and $C^{0,\gamma}$,
and the integrands satisfy the corresponding convexity and
ellipticity assumptions in $\xi$. Freezing the coefficients in
$B_r(z)$ produces a relative error of order $r^\gamma$, summable
along the geometric sequence of radii used above. The difficulty
arises already in the frozen problem. For $p=q=2$, proportional
frozen matrices can be reduced to the identity by a common linear
change of coordinates and a separate normalization of each phase.
For two unrelated matrices there is no such reduction. One would
have to find a replacement for the radial identity of
Lemma~\ref{identity} and control the effect of the freezing error
on the decay and flatness estimates. We refer to
\cite{CDS,KimDini,ST} for related results in this direction.
\end{remark}

\section*{Acknowledgments}

\noindent \textbf{Funding.} D. J. Ara\'ujo gratefully acknowledges support from the Conselho Nacional de Desenvolvimento Cient\'ifico e Tecnol\'ogico (CNPq), Brazil, through grants 420014/2023-3 and 310542/2026-0. This publication is based upon work supported by King Abdullah University of Science and Technology (KAUST) under Award No.~ORFS-CRG12-2024-6430. E. Teixeira gratefully acknowledges support from the Grayce B. Kerr
Chair at Oklahoma State University.

\smallskip

\noindent\textbf{Use of artificial intelligence.} The authors developed the overall
strategy of the proofs. They used ChatGPT and Claude to test their ideas, examine possible obstructions, refine intermediate arguments, and assist in preparing the manuscript, including enhancement of Figure 1. All suggestions were treated as provisional and independently examined by the authors, who assume full responsibility for the results, their proofs and their presentation.

\end{document}